\documentclass[10pt]{amsart}
\usepackage{amssymb,amsthm,amsmath}
\usepackage{mathrsfs}
\usepackage{xcolor}
\usepackage{hyperref}

\calclayout
\newcommand{\CC}{\mathbb{C}}
\newcommand{\RR}{\mathbb{R}}
\newcommand{\TT}{\mathbb{T}}
\newcommand{\DD}{\mathbb{D}}
\newcommand{\NN}{\mathbb{N}}
\newcommand{\A}{\mathcal{A}}
\newcommand{\B}{\mathscr{B}}
\newcommand{\T}{\mathfrak{T}}
\newcommand{\M}{\mathfrak{M}}
\newcommand{\AC}{\mathrm{AC}}
\newcommand{\SG}{\mathrm{SG}}

\newtheorem{theorem}{Theorem}[section]
\newtheorem{definition}[theorem]{Definition}
\newtheorem{lemma}[theorem]{Lemma}
\newtheorem{corollary}[theorem]{Corollary}
\newtheorem{remark}[theorem]{Remark}
\newtheorem{example}[theorem]{Example}
\newtheorem{proposition}[theorem]{Proposition}

\hypersetup{colorlinks=true, citecolor=black, linkcolor=black, urlcolor=black}
\title{Characterisation of absolute continuity for noncommutative tuples}
\author{Sebastian Foks}
\address{Faculty of Applied Mathematics,  AGH University of Krakow,   al. Mickiewicza 30, 30-059,  Krak\'ow, Poland}
\email{sfox@agh.edu.pl}

\begin{document}
\maketitle
\pagestyle{plain}
\vspace{-0.75cm}
\begin{abstract}
We study absolute continuity for tuples of noncommuting contractions. We develop a noncommutative theory of absolute continuity for operator tuples and extend the equivalence between absolute continuity and the weak Henkin property of elementary measures from the polydisc algebra to $C^*$-algebras admitting a polynomially bounded functional calculus. The main tool is a noncommutative analogue of Eschmeier's decomposition theorem for weak Henkin measures, proved in the setting of Clou\^{a}tre--Timko's noncommutative measure theory. This yields a characterisation of absolute continuity for pairs of $q$-commuting operators. The corresponding result in the commutative case follows as a special case.
\end{abstract}
\vspace{0.75cm}
\section{Introduction}
Absolute continuity is one of the key features of operators and has several meanings depending on the type of functional calculus under consideration. Perhaps the most frequently used functional calculus is the representation of the algebra $A(\Omega)$ of analytic functions on a domain $\Omega$ having continuous extensions to its closure, $\overline\Omega$. For a single contraction $T$ the relevant domain is the unit disc, and the Nagy--Foias theorem guarantees absolute continuity of completely non-unitary contractions with respect to the Lebesgue measure on the circle. Here absolute continuity refers to the spectral measure of the minimal unitary dilation of $T$.

This has motivated the study of absolute continuity of representations of uniform algebras $A\subset C(X)$ in Hilbert spaces, where $X$ is a compact Hausdorff space. It was first studied using Szeg\H{o} measures, introduced by Foias and Suciu in \cite{FS}. These are non-negative Borel measures $\mu$ on $X$ such that for any subset $E$ with $\chi_E\cdot L^2(\mu)$ contained in the $L^2(\mu)$-closure $H^2(A,\mu)$ of $A$, one must have $\mu(E)=0$. For so-called $X$-pure representations of Dirichlet algebras, \cite[Theorem 7]{FS} shows that all elementary measures $\mu_f$ for $\Psi$ are Szeg\H{o}. Mlak strengthened the absolute continuity results, showing in \cite{WM} that Szeg\H{o} measures for the disc algebra are absolutely continuous with respect to Lebesgue measure on the circle and have integrable logarithms of Radon--Nikod\'{y}m derivatives. These results were further extended in the work of Szyma\'nski, Szafraniec, Kosiek and other members of Mlak's group in Krak\'ow.

For a normal and contractive operator $N$, absolute continuity of its spectral measure with respect to the harmonic measure on the spectrum is more relevant than that of its dilation. In particular, if $N$ is a minimal normal extension of a pure subnormal operator $S$ \cite{Con}, then it is often the case that $\sigma(S)$ is the closure of a domain $\Omega$, while $\sigma(N)$ is contained in its boundary. Under mild assumptions on $\Omega$, such absolute continuity allows one to construct a functional model for $S$ as a bundle shift, that is, multiplication by the complex coordinate on a Hardy-type space of certain analytic sections of a flat unitary bundle over $\Omega$. See \cite{AD} and \cite{R}.

We consider polynomially bounded tuples of contractions. For a commuting $n$-tuple we show that absolute continuity is equivalent to its elementary measures being weak Henkin. We then extend this approach to the noncommutative setting, in particular to $q$-commuting pairs, building on recent results that establish a continuous noncommutative functional calculus \cite{Pal}. The tools used in the commuting case, especially properties of Henkin measures, are replaced by the noncommutative theory of Henkin functionals from \cite{ClT}.

\section{Preliminaries}

Let $(T_1, \ldots, T_n)$ be an $n$-tuple of contractions on a Banach space $\mathcal{H}$. In the commutative case the functional calculus is defined by $\Psi(f) = f(T_1, \ldots, T_n)$ for all complex polynomials $f$ in $n$ variables. The tuple $(T_1,\ldots,T_n)$ is \emph{polynomially bounded} if, for some constant $C>0$,
$$
     \| f(T_1, \ldots, T_n) \| \le C \cdot \| f \|_{\infty}, \quad f\in \CC[z_1,\dots ,z_n],
$$
where $\| f \|_{\infty}$ denotes the supremum of $|f|$ over the torus $\TT^n$. If the bound $C$ can be taken equal to $1$, we say that the von Neumann inequality holds for this tuple. The polynomial functional calculus then extends by continuity to a representation $\Psi$ of the polydisc algebra $A(\DD^n)$ of continuous functions on $\overline{\DD^n}$ and analytic on $\DD^n$. We regard $A(\DD^n)$ as a uniform algebra on $\TT^n$, that is, a closed unital subalgebra of $C(\TT^n)$ separating the points of ${\TT^n}$.
The closed polydisc $\overline{ \DD^n}$ is identified, via evaluation functionals $\delta{}_z$, with the spectrum $\sigma( A(\DD^n) )$ of this algebra, where $\delta{}_z(u):= u(z)$ for $u\in A(\DD^n)$ and $z\in \overline{\DD^n}$.

For the norm in $A^*\supset \sigma(A)$, the condition $\| \phi - \psi \| < 2$ defines an equivalence relation on $\sigma(A)$, whose equivalence classes are called \emph{Gleason parts} of $\sigma(A)$. For alternative descriptions see \cite[Theorem V.15.8]{Con}. By \emph{trivial parts} we mean parts containing only one point. For the disc algebra $A(\DD)$, the only parts are $\DD$ and the trivial parts $\{\zeta\}$ with $\zeta\in \TT$. An explicit description of Gleason parts for the polydisc algebra can be deduced from the fact that $A(\DD^n)$ is a tensor product algebra: $A(\DD) \widehat{\otimes}A(\DD^{n-1})$. Its Gleason parts are exactly $n$-fold Cartesian products of Gleason parts for $A(\DD)$. This follows by applying \cite[Theorem 5 and Lemma 3]{mochi} in $n-1$ iterations. We thus obtain the following observation.
\begin{proposition}\label{partN}
Any Gleason part of $\sigma(A(\DD^n))$ different from $\DD^n$ is a null set for $A(\DD^n)$ and is contained in $\{(z_1,\dots, z_n)\in \overline{\DD^n}: z_k=\lambda\}$ for some $k\in\{1,\dots ,n\}$ and $\lambda\in \TT$.
\end{proposition}

\section{Measures on the $n$-torus}

The set $M(X)$ of complex regular Borel measures on a compact Hausdorff space $X$ is identified with $C(X)^*$ by the Riesz representation theorem.

For a polynomially bounded $n$-tuple $(T_1,\ldots,T_n)$ we consider the associated representation $\Psi: A(\DD^n)\rightarrow B(\mathcal{H})$. In the Hilbert space setting, for any pair $x,y\in \mathcal{H}$, the inner product $\langle \Psi(u) x, y \rangle$ defines a bounded linear functional on $A(\DD^n)$ with norm bounded by $C\|x\|\|y\|$. This functional extends, non-uniquely, to an element of $C({\TT^n})^*$, and there exist complex Borel measures $\mu_{x,y}\in M({\TT^n})$ such that
$$   \langle \Psi(u) x, y \rangle = \int_{\TT^n}  u \ d\mu_{x,y}, \quad  {u \in A(\DD^n)}.
$$
We call these \emph{elementary measures for} $\Psi$. If $\mathcal{H}$ is a Banach space, one takes $y$ from the dual space $\mathcal{H}^*$ and interprets $\langle x, y\rangle$ as the action of a functional $y$ on a vector $x\in \mathcal{H}$, leaving the above notation unchanged. Taking $\mathcal{H}\times \mathcal{H}^*$ as the index set for families of elementary measures in both cases should cause no confusion. If $\tilde\mu_{x,y}$ is another system of elementary measures for the same $\Psi$, then their differences annihilate $A(\DD^n)$:
$$\mu_{x,y}-\tilde\mu_{x,y} \in A(\DD^n)^\perp:=\{\nu\in M(\TT^n): \,\int u\,d\nu=0 \text{ for all } u\in  A(\DD^n)\}.$$

A \emph{representing measure} at a point $z \in \DD^n$ is a probability Borel measure $\mu$ on $\TT^n$ satisfying
$$u(z) = \int u \ d\mu \quad \text{for all}\quad u \in A(\DD^n).$$

For $n=1$, the normalised arc-length measure is the unique representing measure at $0$ for the disc algebra $A(\DD)$, supported on the circle $\TT$. However, for $n>1$, many measures representing $0$ exist on $\TT^n$, which leads to the notion of \emph{bands of measures} corresponding to Gleason parts of the polydisc algebra.

In particular, the set $\mathcal M_0 = \mathcal M_0(\TT^n )$ of measures $\eta\in M(\TT^n)$ absolutely continuous with respect to some representing measure at $0$ is a \emph{band in} $M(\TT^n)$, that is, a closed linear subspace $\mathcal M$ of $M(\TT^n)$ that contains all measures $\eta$ absolutely continuous with respect to some $\mu\in\mathcal M$ (in symbols, $\eta \ll |\mu|$). Measures $\mu_z$ representing points $z\in\DD^n$ belong to $\mathcal M_0$, but if $z$ belongs to another Gleason part, then $\mu_z$ is singular with respect to any $\eta\in \mathcal M_0$ \cite{Con}.

\begin{definition}\label{aco}
    A polynomially bounded $n$-tuple $(T_1,\ldots,T_n)$ of commuting contractions is \emph{absolutely continuous} if its associated representation $\Psi$ admits a system of elementary measures $\mu_{x,y} \in \mathcal M_0$, that is, absolutely continuous with respect to measures representing points from $\DD^n$.
\end{definition}

For $n=1$, this amounts to absolute continuity with respect to the Lebesgue measure on $\TT = \partial \DD$. This occurs, for example, if $T^m \to 0$ strongly, in which case $T$ is called a $C_{0,\cdot}$ contraction.

\begin{remark}
If, in the Hilbert space case, $(T_1,\ldots,T_n)$ admits a unitary dilation, one may ask whether the definition above implies absolute continuity of the spectral measure of its minimal unitary dilation. A positive answer is given in \cite[Theorem 5.1]{MK}.
\end{remark}

Finally, $\mu\in M(\TT^n)$ is called an \emph{A-measure}, or a \emph{weak Henkin measure} according to \cite{E}, if every \emph{Montel sequence}, that is, a bounded sequence of functions $u_k\in A(\DD^n)$ converging pointwise to zero on $\DD^n$, satisfies $\int u_k\,d\mu \to 0$ as $k\to\infty$. Unlike the unit ball case, some measures $\nu$ absolutely continuous with respect to a weak Henkin measure $\mu$ may not share this property. This leads to the notion of \emph{(strong) Henkin measures}, for which any $\nu$ such that $\nu\ll |\mu|$ is also an A-measure. The latter condition is equivalent to requiring that every bounded sequence $(u_k)$ in $A(\DD^n)$ converging pointwise to $0$ on $\DD^n$ tends to $0$ weak-$*$ in $L^\infty(|\mu|)$.

In \cite[Theorem 1.4]{E}, Eschmeier shows that the set of strong Henkin measures for $A(\DD^n)$ coincides with the band $\mathcal M_0$. In this proof, the following result \cite[Lemma 1.3]{E} is used.
\begin{lemma}\label{EL}
Any weak Henkin measure $\mu\in M(\TT^n)$ admits a decomposition $\mu= \mu_a + \mu_s$, where $\mu_a\in \mathcal M_0$ and $\mu_s\in M(\TT^n)$ is concentrated (with respect to all measures $\mu_0$ representing the zero point) on a null set of $F_\sigma$-type and $\mu_s\in A(\mathbb D^n)^\perp$.
\end{lemma}

We now prove that absolute continuity of a tuple is equivalent to its elementary measures being weak Henkin.

\begin{proposition}\label{MT}
   For a polynomially bounded $n$-tuple of commuting contractions $(T_1,\dots, T_n)$ in a Banach space $\mathcal{H}$, absolute continuity is equivalent to $\Psi$ admitting a system of elementary measures that are weak Henkin.
\end{proposition}

\begin{proof}
We may apply Lemma \ref{EL} and decompose each elementary measure as
$$\mu_{x,y}= \mu_{x,y}^a + \mu_{x,y}^s,$$
where $\mu_{x,y}^a\in \mathcal M_0$ and $\mu_{x,y}^s \in A(\DD^n)^\perp$. Subtracting an annihilating measure from $\mu_{x,y}$ yields another elementary measure for $\Psi$. Thus we obtain the system $\{\mu_{x,y}^a\}_{(x,y)\in \mathcal{H}\times \mathcal{H}^*}$ of elementary measures for $\Psi$.

Conversely, if an elementary measure is not weak Henkin, it cannot belong to $\mathcal M_0$, since every measure in $\mathcal M_0$ is strong Henkin by \cite[Theorem 1.4]{E}.
\end{proof}

\subsection{Apostol's condition} In his study of invariant subspaces for polynomially bounded tuples, Constantin Apostol formulated in \cite{Ap} the following condition. It is weaker than requiring that all $T_j \in C_{0,\cdot}$, as can be seen, for example, for certain absolutely continuous unitary operators.

\begin{definition}\label{apos}
We say that $(T_1,\dots, T_n)$ satisfies \emph{Apostol's condition} if for any $(x,y) \in \mathcal{H}\times \mathcal{H}^*$ and for any $j=1,2,\dots,n$, we have
$$
   \lim_{m\to\infty} \left(\sup_{\substack{\| f \|_{\infty} \le 1 \\ f \in \mathbb{C}[z_1, \ldots, z_n]}} | \langle f (T_1, \ldots, T_n)T_j^m x, y \rangle |\right)=0.
$$
\end{definition}

We relate this condition to absolute continuity. When $\mathcal{H}$ is a Hilbert space and $(T_1,\ldots,T_n)$ satisfies von Neumann's inequality, the equivalence of these conditions was obtained by Marek Kosiek and Alfredo Octavio in \cite{KO}. They used the so-called property (F), which is equivalent to absolute continuity, but only for tuples satisfying von Neumann's inequality.

This inequality holds whenever a unitary dilation exists for the tuple. It is therefore natural to ask whether the result of Kosiek and Octavio can be extended to tuples of Hilbert space operators lacking a unitary dilation.

We show that Apostol's condition is equivalent to the elementary measures being weak Henkin. Proposition \ref{MT} then gives the equivalence of absolute continuity and Apostol's condition, even when no unitary dilation exists.

Assume that Apostol's condition holds. Let us begin with an arbitrary system of elementary measures $\mu_{x,y}$ for $\Psi$. These are weak Henkin measures. Indeed, let $(u_k)$ be a Montel sequence. From the proof of \cite[Proposition 1.8]{Ap}, we conclude that $\langle \Psi(u_k)x,y\rangle =\int u_k d\mu_{x,y}$ converges to zero as $k\to \infty$. Thus the elementary measures are weak Henkin.

To prove the converse, suppose that Apostol's condition fails. Then there exist polynomials $f_m$ bounded by $1$ on $\DD^n$ and some $\epsilon>0$ such that $|\int f_{m}(z)z_j^m d\mu_{x,y}(z)|>\epsilon$ for infinitely many $m$, while $f_{m}(z)z_j^m$ is a bounded sequence in $A(\DD^n)$ converging pointwise to zero on $\DD^n$. Hence $\mu_{x,y}$ is not weak Henkin.

\begin{example}\label{ED} In \cite{CrD}, the following $8\times 8$ commuting matrices $T_1,T_2,T_3$ were considered. For an orthonormal basis $\{e,f_1,f_2, f_3, g_1,g_2,g_3,h\}$ of $\mathbb C^8$, let
 $$T_je=f_j, \,\, T_jf_j=-g_j,\,\,\text{and for } j\neq k \,\, T_jf_k= g_m \text{ where } m\notin\{j,k\},\,\,  T_jg_k=\delta_{jk}h, \,\,T_jh=0. $$ Then it is shown in \cite{CrD} that for $f(z_1,z_2, z_3)=\frac14(z_1z_2z_3 -z_1^3 -z_2^3 -z_3^3)$ one has $\|f\|_\infty <1$ while $\|f(T_1,T_2,T_3)\|\ge 1$, since $f(T_1,T_2,T_3)e=h$. Hence this triple, since it fails von Neumann's inequality, has no unitary dilation. On the other hand, each of these operators is nilpotent. A direct calculation gives $T_j^4=0$. Hence Apostol's condition is satisfied, as all the powers $T_j^m$ vanish for $m > 3$. Also, since $T_j^2T_k=0$ for any $j\neq k$, the subspace of polynomials annihilating this triple has finite codimension in $\CC[z_1,z_2,z_3]$. Indeed, if $n_1+n_2+n_3 >3$, $n_j\in\mathbb Z_+$, then $T_1^{n_1}T_2^{n_2}T_3^{n_3}=0$. This implies polynomial boundedness and Apostol's condition. Thus this triple is absolutely continuous.
\end{example}

\section{Noncommutative Decomposition of Functionals}\label{sec:setting}

The proof of Proposition \ref{MT} uses two properties of a commuting polynomially bounded tuple of contractions: the weak Henkin property and Eschmeier's decomposition from Lemma \ref{EL} of the associated elementary measures on $\TT^n$. We now consider what happens when the tuple is not assumed to commute. Such tuples are common. They include $q$-commuting tuples, in particular pairs of unitaries generating a noncommutative torus. In this section we establish a noncommutative counterpart of Lemma \ref{EL}, in the framework of the noncommutative measure theory of Clou\^{a}tre--Timko \cite{ClT} and Blecher--Clou\^{a}tre \cite{Blecher}. We begin by describing the algebras in which the noncommuting tuples live.

\subsection{Algebras with prescribed commutation relations}

Let $\mathbb{F}_n$ be the free group on generators $s_1,\dots,s_n$, and let $\CC[\mathbb{F}_n]$ be the group algebra with elements of the form $\sum_{g \in \mathbb{F}_n} a_g g$, where each $a_g$ is a complex number, zero for all but finitely many $g \in \mathbb{F}_n$. Let $C^*(\mathbb{F}_n)$ be the completion of $\CC[\mathbb{F}_n]$ in the universal $C^*$-norm. Let $\mathscr I \subseteq C^*(\mathbb{F}_n)$ be any closed two-sided ideal generated by relators of the form $w_1 - w_2$ with $w_1,w_2 \in \CC[\mathbb{F}_n]$. The ideal $\mathscr I$ encodes the desired commutation structure among the generators, for example commuting, $q$-commuting, doubly commuting, anticommuting, or otherwise. Set
$$
\T_{\mathscr I} := C^*(\mathbb{F}_n)/\mathscr I, \qquad \mathfrak{S}_{\mathscr I} := \big(\CC[\mathbb{F}_n]+\mathscr I\big)/\mathscr I.
$$ 
Every element of $\mathfrak{S}_{\mathscr I}$ is a finite linear combination of classes of \emph{words}
$$
x = s_{j_1}^{m_1}\, s_{j_2}^{m_2} \cdots s_{j_k}^{m_k}, \qquad k \in \NN,\ j_1,\dots,j_k \in \{1,\dots,n\},\ m_1,\dots,m_k \in \mathbb Z.
$$
Since the generators need not commute, the letters of a word cannot in general be rearranged into the form $s_1^{m_1}\cdots s_n^{m_n}$, so the order of the letters matters. For brevity we write $x$ also for the class $x+\mathscr I$. Note that $\mathfrak{S}_{\mathscr{I}}$ is a dense $*$-subalgebra of $\T_{\mathscr{I}}$ since $\mathbb{C}[\mathbb{F}_n]$ is dense in $C^*(\mathbb{F}_n)$. We define $\mathfrak{P}_{\mathscr{I}}$ as any unital norm-closed subalgebra of $\T_{\mathscr I}$, that is \emph{not} a $*$-subalgebra. 

Let $(T_1,\dots,T_n)$ be an $n$-tuple of contractions on a Hilbert space $\mathcal{H}$ satisfying, at the operator level, the relations encoded by $\mathscr I$. For $j\in\{1,\dots,n\}$ and $m \in \mathbb Z$, set $m^+ := \max\{m,0\}$, $m^- := -\min\{m,0\}$ and
$$
T_j^{(m)} := \begin{cases} T_j^{\,m}, & m \ge 0, \\[2pt] (T_j^*)^{\,-m}, & m < 0. \end{cases}
$$
Thus $T_j^{(m)} = T_j^{m^+}$ if $m \ge 0$ and $T_j^{(m)} = (T_j^*)^{m^-}$ if $m<0$. The \emph{noncommutative functional calculus} for $(T_1,\dots,T_n)$ is the linear map $\Psi : \mathfrak{S}_{\mathscr I} \to B(\mathcal H)$ which substitutes each block $s_j^{m}$ of a word by the corresponding operator block $T_j^{(m)}$ in the same left-to-right order in which the blocks appear in the reduced word, with no rearrangement of adjoints:
$$
\Psi\big(s_{j_1}^{m_1}\cdots s_{j_k}^{m_k}\big) := T_{j_1}^{(m_1)}\cdots T_{j_k}^{(m_k)},
$$
and which is linear, that is,
\begin{equation}
\Psi(\alpha\, x + \beta\, y) = \alpha\, \Psi(x) + \beta\, \Psi(y), \qquad \alpha,\beta \in \CC,\ x,y \text{ words}. \tag{$\star$}
\end{equation}
If $\Psi$ is continuous, that is, bounded with respect to the norm of $\T_{\mathscr I}$, then it extends by continuity to $\T_{\mathscr I}$, and in particular to the closed subalgebra $\mathfrak P_{\mathscr I}$. We keep the symbol $\Psi$ for this extension.

\subsection{Henkin functionals and the canonical state}

In the noncommutative setting, complex measures are replaced by functionals on a $C^*$-algebra. We work in the setting $\A \subset \T \subset \M$, where $\T:=\T_{\mathscr I}$, $\A:=\mathfrak P_{\mathscr I}$ is a unital norm-closed subalgebra of $\T$, and $\M$ is a von Neumann algebra containing $\T$. 

We denote by $S(\T)$ the state space of $\T$, and call $p\in \T^{**}$ a \emph{projection} if $p=p^2=p^*$. To define absolute continuity and singularity of functionals, we recall the polar decomposition and the \emph{support projection} $s_\varphi$ of a functional $\varphi\in \T^*$. Details may be found in \cite[Thm.~1.14.4]{Sak} and in \cite{ClT}.

For a Banach space $X$ let $j_X : X \to X^{**}$ denote the canonical embedding. For $\varphi \in \T^*$ we put $\hat\varphi := j_{\T^*}(\varphi) \in \T^{***} = (\T^{**})^*$, that is, $\hat\varphi(\xi) = \xi(\varphi)$ for $\xi \in \T^{**}$. This is the weak-$*$ continuous extension of $\varphi$ to $\T^{**}$, where $\T \subset \T^{**}$ via $j_{\T}$. Then there exists a unique positive linear functional $|\varphi|$ and an element $v_\varphi\in \T^{**}$ that is a partial isometry, so that $s_\varphi:=v_\varphi^*v_\varphi$ is a projection, such that
$$ \hat \varphi(\xi) =|\varphi|(\xi v_\varphi )\quad \text{and}\quad \{\xi\in \T^{**}: |\varphi|(\xi^*\xi)=0\}= \T^{**}(1-s_\varphi) . $$

For $\varphi, \psi \in \T^*$, we write $\varphi \ll \psi$ if $|\psi|(\xi^*\xi) = 0$ implies $|\varphi|(\xi^*\xi) = 0$ for all $\xi \in \T^{**}$. Equivalently, this \emph{absolute continuity} is characterised by $s_\varphi \leq s_\psi$. The \emph{singularity} of $\varphi$ and $\psi$ is defined by the orthogonality relation $s_\varphi s_\psi =0$. For more details see \cite[\S2.2]{ClT}.

For a convex set $\Delta \subset S(\T)$, define $\AC(\Delta)$ as the set of functionals absolutely continuous with respect to some element of $\Delta$, and $\SG(\Delta)$ as the set of functionals singular with respect to every element of $\Delta$.

A bounded net $(a_i) \subset \A$ is a \emph{Montel net} if it converges to $0$ in the weak-$*$ topology of $\M$. The set of \emph{Henkin functionals} is
$$
\B = \{\varphi \in \T^* : \varphi|_{\A} \in \operatorname{Hen}_{\M}(\A)\},
$$
where $\operatorname{Hen}_{\M}(\A) \subset \A^*$ consists of the functionals that tend to $0$ on Montel nets.

We write $\A^\perp$ for the set of functionals $\phi \in \T^*$ such that $\phi(a) = 0$ for any $a \in \A$, and we let $\Omega$ be the weak-$*$ closure of the convex hull of $\{|\varphi| : \varphi \in \A^\perp, \|\varphi\|=1\}$.

To obtain a noncommutative analogue of $\mathcal M_0$ we use the \emph{canonical state} $\tau$. Namely, let $\tau$ be defined by $\tau(f)=\alpha_0$, where $f \in \mathfrak{S}_{\mathscr{I}}$ (and $\tau$ is extended by continuity to $f \in \T$), with $\alpha_0 \in \CC$ being its ``constant term''. In the commutative case, where $\A = A(\DD^n)$ and $\T=C(\TT^n)$, we have $\tau(f)=f(0)$ for $f\in A(\DD^n)$, so any state on $\T$ extending $\tau|_{\A}$ is a representing measure at $0$, that is, an element of $\mathcal M_0$. Define
$$
\mathscr{R}_0:=\{\rho\in\ S(\T):\rho|_{\A}=\tau|_{\A}\}.
$$
This set is convex and weak-$*$ closed in $\T^*$, hence also norm-closed. Then $\mathscr{R}_0$ corresponds to the classical set of representing measures at $0$ used to define $\mathcal M_0$, and $\AC(\mathscr{R}_0)$ corresponds to $\mathcal M_0$ itself. By \cite[Lem. 3.1]{ClT}, $\AC(\mathscr{R}_0)$ is itself a norm-closed subset of $\T^*$, so it is exactly this closed band.

\subsection{Decomposition of Henkin functionals}

The noncommutative analogue of the Glicksberg--K\"onig--Seever theorem \cite[Thm.\ 9.4.4]{HR} is the following decomposition theorem, due to Clou\^{a}tre--Timko \cite[Thms.~3.5, 3.7]{ClT}.

\begin{theorem}
 \label{thm:decomp}
Let $\Delta\subset S(\T)$ be weak-$*$ closed and convex. Then any $\varphi\in\T^*$ admits a unique decomposition $\varphi=\varphi_a+\varphi_s$ with $\varphi_a\in\AC(\Delta)$, $\varphi_s\in\SG(\Delta)$. Moreover, there exists an $F_\sigma$ projection $p\in\T^{**}$ such that $\varphi_s$ is concentrated on $p$, which means that $|\varphi_s|(p)=|\varphi_s|(1)$ and $\hat\delta(p)=0$ for every $\delta\in\Delta$. 
\end{theorem}

\begin{remark}
    Theorem 3.7 in \cite{ClT} assumes that $\varphi_s$ is a state, which allows the moduli to be omitted from the statement. If $\varphi_s$ is not assumed to be a state, the proof remains identical to that of \cite[Theorem 3.7]{ClT}, except that the moduli are retained. See arXiv:2105.11295, which is the preprint version of \cite{ClT}.
\end{remark}

A projection is $F_\sigma$ if it is a countable supremum of closed projections, where a \emph{closed} projection $p \in \T^{**}$ is one for which $1-p$ is the supremum of an increasing net of positive contractions in $\T$. Forelli's lemma \cite[Lem.\ 9.5.5]{HR} corresponds to the following property \cite{Blecher}.

\begin{definition}[$\sigma$-Forelli property] \label{def:forelli}
$\A$ has the $\sigma$-Forelli property with respect to $\Delta$ if for every $F_\sigma$ projection $p\in\AC(\Delta)^\perp$ there exists a contractive net $(a_i)\subset\A$ such that $p a_i\to0$ weak-$*$ in $\T^{**}$ and $\varphi(1-a_i)\to0$ for all $\varphi\in\AC(\Delta)$.
\end{definition}

The $\sigma$-Forelli property follows from the following F.\&M.\,Riesz property \cite[Thm. 6.5]{Blecher}.

\begin{definition}[F.\&M.\,Riesz property] \label{def:riesz}
$\A$ has the \emph{F.\&M.\,Riesz property} with respect to $\Delta$ if for every $\varphi \in \A^\perp$ we have that $\varphi_a, \varphi_s \in \A^\perp$ as well.
\end{definition}

We now state the noncommutative decomposition for Henkin functionals.

\begin{theorem}[Noncommutative decomposition for Henkin functionals] \label{thm:main}
Let $\A \subset \T \subset \M$ be as above. Assume that:
\begin{enumerate}
\item[(A1)] Any bounded net $(a_i) \subset \A$ satisfying $\omega(a_i) \to 0$ for every $\omega \in \AC(\mathscr{R}_0)$ is a Montel net.
\item[(A2)] $\AC(\mathscr{R}_0) \subset \B$.
\item[(A3)] $\A$ has the $\sigma$-Forelli property with respect to $\mathscr{R}_0$.
\end{enumerate}
Then every $\varphi \in \B$ admits a unique decomposition
$$
\varphi = \varphi_a + \varphi_s, \qquad \varphi_a \in \AC(\mathscr{R}_0), \quad \varphi_s \in \SG(\mathscr{R}_0),
$$
and, moreover, $\varphi_s$ annihilates $\A$.
\end{theorem}

\begin{proof}
Apply Theorem~\ref{thm:decomp} with $\Delta=\mathscr{R}_0$ to obtain the unique decomposition $\varphi=\varphi_a+\varphi_s$, with $\varphi_a\in\AC(\mathscr{R}_0)$ and $\varphi_s\in\SG(\mathscr{R}_0)$. By (A2), $\varphi_a\in\B$, so $\varphi_s=\varphi-\varphi_a\in\B$.

Let $p\in\AC(\mathscr{R}_0)^\perp$ be the $F_\sigma$ projection on which $\varphi_s$ is concentrated as in Theorem~\ref{thm:decomp}. By (A3) there exists a bounded net $(a_i)\subset\A$ with $p a_i\to0$ weak-$*$ and $\omega(1-a_i)\to0$ for all $\omega\in\AC(\mathscr{R}_0)$. Set $f_i:=1-a_i$. By (A1), $(f_i)$ is Montel.

Now fix $f\in\A$. Since $p a_i\to0$ weak-$*$,
$$
\hat\varphi_s(f_i f)=|\varphi_s|\bigl(p f_i f v_{\varphi_s}\bigr)\to |\varphi_s|\bigl(p f v_{\varphi_s}\bigr)=\hat\varphi_s(f).
$$
As $\hat\varphi_s$ extends $\varphi_s$ and $f_i f\in\A$, we have $\varphi_s(f_i f)\to\varphi_s(f)$. The net $(f_i f)$ is also Montel, hence $\varphi_s(f)=\lim_i\varphi_s(f_i f)=0$.
\end{proof}

\section{Absolute continuity for noncommutative operators}\label{sec:app}

Let $(T_1,\dots,T_n)$ be an $n$-tuple of contractions on a Hilbert space $\mathcal{H}$ satisfying the relations encoded by $\mathscr I$ and having continuous functional calculus $\Psi$ as defined in $(\star)$. We say that $(T_1, \ldots, T_n)$ is \emph{absolutely continuous}, cf. Definition \ref{aco}, if $\Psi$ admits a system of \emph{elementary functionals} $\{\varphi_{x,y}\ : x,y \in \mathcal{H}\}$, that is,
$$ \varphi_{x,y}(f) := \langle \Psi(f)x, y\rangle, \qquad f \in \A,$$
such that $\varphi_{x,y} \in \mathrm{AC}(\mathscr{R}_0)$ for any $x,y \in \mathcal{H}$.

\begin{proposition}\label{thm:main_app}
Let $(T_1, \ldots, T_n)$ be a tuple of contractions on a Hilbert space $\mathcal{H}$ with continuous functional calculus $\Psi$ as defined in $(\star)$, and let the triple $\A \subset \T \subset \M$ satisfy (A1)--(A3). For $x, y \in \mathcal{H}$, the functionals $\varphi_{x,y}(f) := \langle \Psi (f) x, y \rangle$ are absolutely continuous with respect to some state in $\mathscr{R}_0$ if and only if $\Psi$ admits a system of elementary functionals that are Henkin.
\end{proposition}

\begin{proof}
The argument is the same as in the proof of Proposition \ref{MT}.
\end{proof}

\begin{example}
In the $n$-dimensional commutative case we obtain $\T_{\mathscr{I}} = C^*(\mathbb{Z}^n) \cong C(\TT^n)$. The von Neumann algebra obtained as the weak-$*$ closure of $C(\TT^n)$ is $L^\infty(\TT^n)$. Taking $C(\TT^n)$ as the $C^*$-algebra, we can choose $A(\DD^n)$ as our norm-closed subalgebra. Thus we consider the triple $A(\DD^n) \subset C(\TT^n) \subset L^\infty(\TT^n)$. In this case $\mathscr{R}_0$ is the set of probability Borel measures $\mu$ on $\TT^n$ such that $\int u\,d\mu=u(0)$ for all $u\in A(\DD^n)$, that is, the set of representing measures at $0$, and $\AC(\mathscr{R}_0)$ is the band $\mathcal M_0$.
\begin{enumerate}
    \item[(A1)] Let $(a_i) \subset A(\DD^n)$ be a bounded sequence such that $\int_{\TT^n} a_i\,d\nu \to 0$ for all $\nu \in \AC(\mathscr{R}_0)$. Since evaluation at any point $x \in \DD^n$ is represented by a measure $\mu_x$ that is absolutely continuous with respect to some $\mu_0 \in \mathscr{R}_0$, we obtain $a_i(x) = \int_{\TT^n} a_i\,d\mu_x \to 0$. Hence $(a_i) \to 0$ pointwise on $\DD^n$, and $(a_i)$ is a Montel sequence.
    \item[(A2)] This follows from \cite[Prop. 1.1]{E}.
    \item[(A3)] This is the classical Forelli lemma \cite[Lem. 9.5.5]{HR}.
\end{enumerate}
All hypotheses hold, so Proposition \ref{thm:main_app} yields the equivalence between elementary measures being weak Henkin and absolute continuity of the tuple, via \cite[Lem. 2.6]{ClT}, relating functional and measure absolute continuity.
\end{example}

\subsection{Noncommutative form of Apostol's condition}
Generalising Definition \ref{apos}, a tuple $(T_1,\dots, T_n)$ is said to satisfy \emph{Apostol's condition} if for every $x,y \in \mathcal{H}$ and $j=1,\dots,n$,
$$\lim_{m\to\infty} \left( \sup_{\substack{\|f\|_{\T} \leq 1 \\ f \in \A}} | \langle \Psi(f)T_j^m x, y \rangle |\right)=0,$$
where $\| f\|_{\T}$ denotes the natural quotient norm.

To show the equivalence between absolute continuity and Apostol's condition in the general noncommutative case, we need the following two additional conditions:
\begin{enumerate}
\item[(A4)] For every $j \in \{1, \ldots, n\}$ and every bounded set $\mathcal P \subset \A$, the sequence $(a \, s_j^m)_{m\in\mathbb N}$ is a Montel sequence as $m\to\infty$ uniformly with respect to $a \in \mathcal P$.
\item[(A5)] Apostol's condition implies $\varphi_{x,y} \in \mathscr{B}$.
\end{enumerate}
Under (A4), $\varphi_{x,y} \in \mathscr{B}$ implies Apostol's condition (see the proof of Proposition \ref{MT}). Together with (A5), this gives the equivalence of Apostol's condition and $\varphi_{x,y} \in \mathscr{B}$ whenever both (A4) and (A5) are satisfied.

Thus, under conditions (A4) and (A5), absolute continuity is equivalent to Apostol's condition. For the commutative case these two conditions are satisfied: Condition (A4) follows trivially, as the coordinate functions of $A(\DD^n)$ take values inside the polydisc and pointwise convergence implies weak-$*$ convergence, and condition (A5) follows from \cite[Prop. 1.8]{Ap}.

\section{Application to $q$-commuting operators}

The preceding results apply to $q$-commuting operator tuples. This gives a notion of absolute continuity in the $q$-commuting setting and provides its characterisation.

Let $q = [q_{ij}]_{1 \le i,j \le n} \in \mathbb{C}^{n \times n}$ with $|q_{ij}| = 1$ and $q_{ji} = q_{ij}^{-1}$. A tuple $(T_1, \ldots, T_n)$ is said to be \emph{$q$-commuting} if $T_i T_j = q_{ij} T_j T_i$ for all $i \neq j$. Pal, Sahasrabuddhe and Tomar \cite{Pal} showed that for such tuples the \emph{Brehmer condition}
$$
\sum_{\{\alpha_1, \ldots, \alpha_m\} \subset \mathcal{U}} (-1)^m (T_{\alpha_1} \cdots T_{\alpha_m})^*(T_{\alpha_1} \cdots T_{\alpha_m}) \ge 0, \qquad \text{for every subset } \mathcal{U} \subset \{1, \ldots, n\},
$$
holds if and only if $(T_1, \ldots, T_n)$ admits a regular $q$-commuting unitary dilation $(U_1, \ldots, U_n)$ on a superspace $K \supset \mathcal{H}$, that is, $\mathbf{T}^{*m_-} \mathbf{T}^{m_+} = P_{\mathcal{H}}\, \mathbf{U}^{*m_-} \mathbf{U}^{m_+}\big|_{\mathcal{H}}$ for all $m \in \mathbb{Z}^n$, in the multi-index notation $\mathbf{T}^{m_+} := T_1^{m_1^+} \cdots T_n^{m_n^+}$ and $\mathbf{T}^{*m_-} := (T_1^*)^{m_1^-} \cdots (T_n^*)^{m_n^-}$.

This is an instance of a general construction with $\mathscr I = \mathscr I_q$, the ideal of $C^*(\mathbb{F}_n)$ generated by the relations
$$
s_is_j - q_{ij}\, s_js_i, \qquad s_is_j^{-1} - \bar q_{ij}\, s_j^{-1}s_i \qquad (1 \le i < j \le n),
$$
the first being the $q$-commuting relation and the second the doubly $q$-commuting relation. For a tuple $(T_1, \ldots, T_n)$ of $q$-commuting unitary operators, these two relations define equivalent structures.

Modulo $\mathscr I_q$, every word is a unimodular multiple of a \emph{sorted monomial} $\mathbf x^{\mathbf m} := s_1^{m_1}\cdots s_n^{m_n}$, $\mathbf m \in \mathbb Z^n$, so $\mathfrak S_{\mathscr I_q}$ is spanned by sorted monomials. Because $(T_1,\dots,T_n)$ is (doubly) $q$-commuting, every block $(T_j^*)^{m_j^-}$ may be freely commuted past every block $T_i^{m_i^+}$ lying to its left at the cost of a unimodular scalar $q_{ij}^{-m_i^+m_j^-}$, so the order-preserving product $\Psi(\mathbf x^{\mathbf m}) = T_1^{(m_1)}\cdots T_n^{(m_n)}$ can be rearranged into the fully sorted form
$$
\Psi(\mathbf{x}^{\mathbf m}) = \left[ \prod_{1 \le i < j \le n} q_{ij}^{-m_i^+ m_j^-} \right]\; \big(T_1^{m_1^-}\big)^* \cdots \big(T_n^{m_n^-}\big)^* \; T_1^{m_1^+} \cdots T_n^{m_n^+},
$$
which resembles Brehmer's positivity condition. Together with the linearity $(\star)$, this formula determines $\Psi$ on the whole of $\mathfrak{S}_{\mathscr I_q}$. 

\begin{example}
Let $\mathbf m=(2,-3,1)\in\mathbb Z^3$, so $m_1^+=2$, $m_2^-=3$, $m_3^+=1$. By definition of $\Psi$,
$$
\Psi(\mathbf x^{\mathbf m})=T_1^{(2)}T_2^{(-3)}T_3^{(1)}=T_1^{2}(T_2^*)^{3}T_3,
$$
while the sorted expression gives, for generic $q_{12},q_{13},q_{23}\in\TT$,
$$
q_{12}^{-m_1^+m_2^-}q_{13}^{-m_1^+m_3^-}q_{23}^{-m_2^+m_3^-}\,(T_2^*)^{3}T_1^{2}T_3
=q_{12}^{-6}\,(T_2^*)^{3}T_1^{2}T_3,
$$
since $m_1^+m_3^-=m_2^+m_3^-=0$.

We check that the two expressions agree by moving adjoints one factor at a time. Since
$$
T_1T_2^*=\overline{q_{12}}\,T_2^*T_1=q_{12}^{-1}\,T_2^*T_1,
$$
we obtain, moving $T_1^2$ across $(T_2^*)^3$,
$$
T_1^2T_2^*=q_{12}^{-2}T_2^*T_1^2,\qquad
T_1^2(T_2^*)^2=q_{12}^{-4}(T_2^*)^2T_1^2,\qquad
T_1^2(T_2^*)^3=q_{12}^{-6}(T_2^*)^3T_1^2.
$$
Each of the $m_1^+m_2^-=2\cdot3=6$ elementary transpositions contributes one factor $q_{12}^{-1}$. Since $m_3^-=0$, the block $T_3$ is already in the correct position and need not be moved. Thus
$$
T_1^2(T_2^*)^3T_3=q_{12}^{-6}(T_2^*)^3T_1^2T_3,
$$
which agrees with the sorted expression for $\Psi(\mathbf x^{(2,-3,1)})$ for the (doubly) $q$-commuting tuple $(T_1, T_2, T_3)$.
\end{example}

By \cite[Thm. 2.11]{Pal}, the von Neumann inequality $\|\Psi(f)\| \le \|f\|$, and hence the continuity of $\Psi$, holds whenever $(T_1, \ldots, T_n)$ satisfies any one of the following conditions: (i) it consists of isometries, (ii) it is doubly $q$-commuting, or (iii) it is a row contraction, that is, $\sum_i \|T_i h\|^2 \le \|h\|^2$ for all $h \in \mathcal{H}$. Each of these conditions implies the Brehmer condition. In particular, any tuple of $q$-commuting unitary operators satisfies Brehmer's condition, so the associated $q$-commuting functional calculus is automatically continuous by the von Neumann inequality.

\subsection{The noncommutative torus.} Let $\theta \in \RR$ and let $\mathcal{H} = L^2(\TT^2)$. Define unitary operators $U, V$ on $\mathcal{H}$ by
$$Uf(v,w) = e^{iv} f(v,w), \qquad Vf(v,w) = e^{iw} f(v+2\pi\theta, w), \qquad (v,w) \in \TT^2,$$
so that $VU = e^{2\pi i \theta} UV$. The \emph{noncommutative torus} $C_\theta(\TT^2)$ is the $C^*$-algebra generated by $U$ and $V$, that is, the closed linear span in $B(\mathcal{H})$ of the monomials $U^m V^l$, $m,l \in \mathbb{Z}$. Equivalently, it may be described as the universal $C^*$-algebra generated by two unitaries $U,V$ satisfying $VU = e^{2\pi i \theta} UV$. Accordingly, we define the von Neumann algebra $L_\theta^\infty (\TT^2)$ as the weak-$*$ closure of $C_\theta(\TT^2)$.

Every polynomial $x$ in $U$ and $V$ may be written as a finite sum $x = \sum \alpha_{m,l}(x) U^m V^l$, with coefficients recovered as $\alpha_{m,l}(x) = \langle x e_{0,0}, e_{m,l}\rangle$, where $\{e_{r,s}\}$ denotes the orthonormal basis of $\mathcal{H}$, $e_{r,s} (v,w) = e^{i(rv+sw)}$. With this notation, the functional
$$\tau(x) = \langle x e_{0,0}, e_{0,0}\rangle = \alpha_{0,0}(x), \qquad x \in L_\theta^\infty (\TT^2)$$
defines a normal, faithful, finite, normalised trace on $L_\theta^\infty (\TT^2)$. 

We define the following algebras. Let
$$
\Gamma_+ := \{(m,l)\in\mathbb Z^2 : m>0\}\cup\{(0,l)\in\mathbb Z^2 : l>0\}, \qquad \Gamma := \Gamma_+\cup\{(0,0)\},
$$
and
$$
\A_\theta := \overline{\operatorname{span}}^{\,\|\cdot\|}\{U^mV^l : (m,l)\in\Gamma\}\subset C_\theta(\TT^2),$$
$$\A_\theta^0 := \ker\big(\tau|_{\A_\theta}\big)=\overline{\operatorname{span}}^{\,\|\cdot\|}\{U^mV^l : (m,l)\in\Gamma_+\}\subset\A_\theta.
$$
We work with the triple $\A_\theta \subset C_\theta(\TT^2) \subset L_\theta^\infty (\TT^2)$. The algebra $\A_\theta$ is an analytic, norm-closed subalgebra of $C_\theta(\TT^2)$ in the sense of \cite[Section 2]{Exel}.

\begin{theorem}[{\cite[Thm.~12]{Exel}}]\label{thm:exel}
Let $\varphi\in C_\theta(\TT^2)^*$ vanish on $\A_\theta^0$, and let $\varphi=\varphi_a+\varphi_s$ be its Lebesgue decomposition with respect to $\tau$. Then $\varphi_a$ and $\varphi_s$ vanish on $\A_\theta^0$, and $\varphi_s(1)=0$.
\end{theorem}

By \cite[Lem. 7.2]{Blecher}, we have $(L_\theta^\infty (\TT^2))_* = \AC(\{\tau\})$, where $(L_\theta^\infty (\TT^2))_*$ is the predual of $L_\theta^\infty (\TT^2)$. Indeed, by \cite[Prop.~2.2]{ChenYin}, $\tau$ is a faithful normal tracial state on $L_\theta^\infty (\TT^2)$.

To verify absolute continuity for  $(U,V)$ in the setting of $\A_\theta\subset C_\theta(\TT^2) \subset L_\theta^\infty(\TT^2)$, we verify the conditions (A1)--(A3).

\begin{theorem}\label{a1_a3_nc}
    Conditions (A1)--(A3) of Theorem \ref{thm:main} are satisfied for the triple $\A_\theta \subset C_\theta(\TT^2) \subset L_\theta^\infty(\TT^2)$.
\end{theorem}

\begin{proof}
    \noindent
    \begin{itemize}
        \item[(A1)] Since $\tau \in \mathscr{R}_0$, monotonicity of $\AC$ gives $(L_\theta^\infty(\TT^2))_* = \AC(\{\tau\}) \subset \AC(\mathscr{R}_0)$. For $x \in (L_\theta^\infty(\TT^2))_*$ we thus have $x \in \AC(\mathscr{R}_0)$, so the hypothesis that $\omega(a_i) \to 0$ for all $\omega \in \AC(\mathscr{R}_0)$, applied to $\omega = x$, yields $x(a_i) \to 0$ for all $x \in (L_\theta^\infty(\TT^2))_*$. Hence $a_i \to 0$ weak-$*$ in $L_\theta^\infty(\TT^2)$, so $(a_i)$ is Montel.
        \item[(A2)] For $\varphi \in \mathscr{R}_0$ and a Montel net $(a_i) \subset \A_\theta$, we have $\varphi(a_i) = \tau(a_i) \to 0$, since $\tau \in \AC(\{\tau\}) = (L_\theta^\infty(\TT^2))_*$ and $(a_i)$ converges to $0$ weak-$*$ in $L_\theta^\infty(\TT^2)$. Hence $\mathscr{R}_0 \subset \B$. We now show that $\AC(\mathscr{R}_0) \subset \B$ as well. We first prove that $\mathscr{R}_0 \subset \AC(\{\tau\})$. Fix an arbitrary $\rho \in \mathscr{R}_0$ and define $\eta = \rho - \tau$. Then $\eta \in \A_\theta^\perp$. Decompose $\eta$ with respect to $\{\tau\}$ as $\eta = \eta_a + \eta_s$, where $\eta_a \in \AC(\{\tau\}) = (L_\theta^\infty(\TT^2))_*$ and $\eta_s$ is the singular part. In particular, $\eta_a = \rho_a - \tau$ and $\eta_s = \rho_s$. Since if $\eta \in \A_\theta^\perp$ then $\eta \in (\A_\theta^0)^\perp$ as well, then by \cite[Thm.~12]{Exel}, both $\eta_a$ and $\eta_s$ lie in $(\A_\theta^0)^\perp$. Since $\rho_s$ is a positive functional that vanishes on $\A_\theta^0$ and $\rho_s(1)=0$, we have $\eta_s = \rho_s = 0$. Consequently, $\rho = \rho_a + \rho_s = \rho_a \in \AC(\{\tau\}) = (L_\theta^\infty(\TT^2))_*$. As $\rho \in \mathscr{R}_0$ was arbitrary, we obtain $\mathscr{R}_0 \subset \AC(\{\tau\})$. Now let $\psi \in \AC(\mathscr{R}_0)$, so that $\psi \ll \varphi$ for some $\varphi \in \mathscr{R}_0$. By the noncommutative Radon--Nikod\'{y}m theorem \cite[Thm. 2.7]{ClT} there are elements $t,s \in C_\theta(\TT^2)$ with,
        $$\psi(a_i) = \varphi(a_i t) = \tau(a_i t s) = x(a_i) \to 0$$
        for every Montel net $(a_i) \subset \A_\theta$, where $x := \tau(\,\cdot\,ts) \in (L_\theta^\infty(\TT^2))_*$. Thus $\psi \in \B$, and since $\psi \in \AC(\mathscr{R}_0)$ was arbitrary, we conclude $\AC(\mathscr{R}_0) \subset \B$.
        \item[(A3)] Let $\varphi\in\A_\theta^\perp$ and let $\varphi=\varphi_a+\varphi_s$ be its
        Lebesgue decomposition with respect to $\tau$. Since $\varphi$ vanishes on $\A_\theta^0$,
Exel's theorem gives that $\varphi_a,\varphi_s$ vanish on $\A_\theta^0$ and
$\varphi_s(1)=0$. As $\A_\theta=\A_\theta^0+\CC1$, we get $\varphi_s\in\A_\theta^\perp$,
hence $\varphi_a=\varphi-\varphi_s\in\A_\theta^\perp$. Because, as a consequence of the proofs of (A1) and (A2) above, $\AC(\mathscr R_0) = \AC(\{\tau\})$, this is also the unique decomposition with respect to
$\mathscr R_0$. Thus $\A_\theta$ has the F.\&M.\,Riesz property with respect to
$\mathscr R_0$, and \cite[Thm.~6.5]{Blecher} gives the $\sigma$-Forelli property of $\A_\theta$.
    \end{itemize}
\end{proof}

\begin{remark}
    In the setting of $\A_\theta \subset C_\theta(\TT^2) \subset L_\theta^\infty(\TT^2)$, absolute continuity of a $q$-commuting pair of unitary operators $(U, V)$ is equivalent to its elementary functionals being Henkin.
\end{remark}

Finally, we show absolute continuity for a pair of $q$-commuting unitaries in that setting.

\begin{lemma}\label{lem:torus}
For the triple $\A_\theta \subset C_\theta(\TT^2) \subset L_\theta^\infty(\TT^2)$, the elementary functionals are Henkin.
\end{lemma}

\begin{proof}
Let $(a_i)\subset\A_\theta$ be a Montel net. Write $\hat f(m,l):=\alpha_{m,l}(f)=\langle f e_{0,0},e_{m,l}\rangle$ for the Fourier coefficients of $f\in L_\theta^\infty(\TT^2)$. Since $Ue_{r,s}=e_{r+1,s}$ and $Ve_{r,s}=e^{2\pi i\theta r}e_{r,s+1}$, we have
$$U^mV^le_{r,s}=e^{2\pi i\theta rl}\,e_{r+m,\,s+l}.$$
Take $x=e_{r,s}$ and $y=e_{r',s'}$. For $f=\sum \hat f(m,l)\,U^mV^l\in\A_\theta$, orthonormality gives
$$
\varphi_{x,y}(f)=\langle \Psi(f)e_{r,s},e_{r',s'}\rangle=
\begin{cases}
e^{2\pi i\theta r(s'-s)}\,\hat f(r'-r,\,s'-s), & r'\ge r,\\
0, & \text{otherwise},
\end{cases}
$$
since $\hat f(m,l)=0$ whenever $(m,l) \notin \Gamma$. Since $(a_i)$ is a Montel net, $\hat{a}_i(m,l) \to 0$ for all $m,l$, hence
$$\varphi_{x,y}(a_i)=e^{2\pi i\theta r(s'-s)}\,\hat a_i(r'-r,\,s'-s)\to0 .$$ By density of the linear span of the basis vectors, this will also hold for any $x,y \in \mathcal{H}$
\end{proof}

\begin{corollary}\label{hattheta}
    In the setting $\A_\theta \subset C_\theta(\TT^2) \subset L_\theta^\infty(\TT^2)$, by Theorem \ref{a1_a3_nc}, Lemma \ref{lem:torus} and Proposition \ref{thm:main_app}, the tuple $(U,V)$ is absolutely continuous.
\end{corollary}

\end{document}